%% file: BMO_Condition_for_Substitution_Sequences.tex
\documentclass[12pt,reqno]{amsart}
\usepackage[english]{babel}
\usepackage{graphicx} 
\usepackage[section]{placeins}
\usepackage{amsmath, color}
\usepackage{amsfonts}
\usepackage{hyperref}
\usepackage{mathrsfs}
\usepackage{amsthm}
\usepackage{dsfont}
\usepackage{tikz-cd}
\usepackage[top=4cm,bottom=4cm,left=3.5cm,right=3.5cm]{geometry}

\numberwithin{equation}{section}
\newcommand{\R}{\mathbb{R}}

\newcommand{\C}{\mathbb{C}}
\newcommand{\Z}{\mathbb{Z}}
\newcommand{\N}{\mathbb{N}}
\renewcommand{\AA}{\mathcal{A}}

\newcommand{\absolute}[1]{\left|#1\right|}
\newcommand{\disc}{\operatorname{disc}}
\newcommand{\inner}[2]{\left\langle#1,#2\right\rangle}
\newcommand{\set}[1]{\left\{#1\right\}}

\newcommand{\norm}[1]{\left\| #1 \right\|}
\DeclareMathOperator{\Mean}{Mean}
\DeclareMathOperator{\spn}{Span}

\title{BMO Condition for Substitution Sequences}
\author{Lipaz Cohen}
\address{Lipaz Cohen, Department of Mathematics, Ben-Gurion University of the Negev} 
\email{lipazco@post.bgu.ac.il}

\author{Yaar Solomon}
\address{Yaar Solomon, Department of Mathematics, Ben-Gurion University of the Negev} 
\email{yaars@bgu.ac.il}

\date{}

\newtheorem{theorem}{Theorem}[section]

\newtheorem{lemma}[theorem]{Lemma}
\newtheorem{proposition}[theorem]{Proposition}
\newtheorem*{remark*}{Remark}

\newtheorem{definition}[theorem]{Definition}
\theoremstyle{definition}

\newtheorem*{remark}{Remark}

\begin{document}

\newcommand{\br}[1]{\left(#1\right)}

\maketitle
\markboth{\shorttitle}{\shorttitle}

\begin{abstract}
    We study Delone sets $D\subseteq \R$, viewed as strictly increasing sequences $(c_n)_{n\in \Z}$, that arise from primitive substitution rules. We show that the question of whether $(c_n)$ is of bounded mean oscillation (BMO) relative to an arithmetic progression can be reduced, in most cases, to a simple condition on the eigenvalues and generalized eigenspaces of the substitution matrix, matching the threshold of Solomon for bounded displacement. We also treat the borderline case $|\lambda_t|=1$, proving non-BMO behavior in the case where there is a Jordan chain of length at least three. Furthermore, we construct a primitive substitution rule with a simple eigenvalue $\lambda_t=1$ whose sequences are not BMO. To handle this delicate case, we develop a matrix method that tracks small changes in discrepancy from one prefix to the next, revealing fluctuations that whole-word counts do not detect.
\end{abstract}

\section{Introduction}
A subset $D\subseteq \R$ is called a Delone set if it is uniformly discrete and relatively dense. That is, there exist constants $r,R>0$ such that $|x-y|\geq r$ for all distinct $x,y\in D$, and every interval of length $2R$ intersects $D$. Ordering the elements of $D$ in increasing order, we identify a Delone set in $\R$ with a strictly increasing bi-infinite sequence $(c_n)_{n\in \Z}$. We say that  $D_1\subseteq \R$ is a bounded displacement (BD) of $D_2\subseteq \R$ if there exist a constant $\alpha >0$ and a bijection $\Psi:D_1 \to \alpha \cdot D_2$ such that
\[
\sup_{x\in D_1} |x-\Psi(x)| < \infty.
\]
In this paper, we study an average-case relaxation of BD given by the discrete bounded mean oscillation (BMO) condition:

\begin{definition}
    We say that a sequence $(c_n)_{n\in\Z}$ is \emph{BMO to an arithmetic progression}, or \emph{in BMO}, and denote $(c_n)\in \operatorname{BMO}$, if 
    \begin{equation}\label{eq:BMO}
    \exists C>0\:\forall n<m:\quad 
        \frac{1}{m-n}\sum_{k=n}^{m-1}\absolute{c_k-k - \frac{\sum_{j=n}^{m-1}c_j - \sum_{j=n}^{m-1}j}{m-n}}\le C.
    \end{equation}   
\end{definition}

We say that a Delone set $D \subseteq \R$ has asymptotic density $\alpha>0$ if
\[
\lim_{n\to \infty} \frac{\#\br{D\cap [-n,n]}}{2n}=\alpha.
\]
Note that if $D$ is BD to $\Z$ with scaling constant $\alpha>0$, then its asymptotic density exists and equals $\alpha^{-1}$. We show in Section \ref{sec:preliminaries} that if the assymptotic density of a Delone set $D$ is not 1 then $D$ is not in BMO (see Proposition \ref{prop:Asymptotic1}). Since a Delone set $D=(c_n)_{n\in \Z}$ always has a positive asymptotic density, we rescale $D$ so that its asymptotic density equals 1. 

As we prove in Section 2 (Proposition \ref{prop:BDImpliesBMO}), any Delone set of density 1 that is BD to $\Z$ is also BMO to an arithmetic progression. For general Delone sets of density 1, however, the converse fails. For instance, $c_n = n+\log(|n|+1) $ defines a Delone set that is BMO to an arithmetic progression but not BD to $\Z$ (see Lemma \ref{lem:BMO_but_not_BD} below). 

In this paper, we restrict our attention to one-dimensional Delone sets that arise from primitive substitution rules $\varrho$ on a finite alphabet $\AA_n$ (see Section~\ref{sec:preliminaries}), and ask when the resulting sequences $(c_n)_{n\in \Z}$ are BMO to an arithmetic progression. Associated to $\varrho$ is its substitution matrix $M_{\varrho}$, whose eigenvalues we order by absolute value as $\lambda_1 >|\lambda_2|\geq \dots \ge |\lambda_n|$.

A finite word in $\AA^*_n$ is \emph{legal} if it occurs as a consecutive block in
$\varrho^k(a)$ for some letter $a$ and some $k\geq0$.
We write $X_\varrho$ for the set of bi-infinite sequences all of whose
finite blocks are legal. To $x\in X_\varrho$ we associate its endpoint
sequence by setting $c_0=0$ and $c_{j+1}-c_j=\ell(x_j)$ for $j\in\Z$.
Here the tile lengths $\ell(a)$ are the entries of a positive left
Perron--Frobenius eigenvector of $M_\varrho$, scaled so that the
endpoint set has density one.

The analogous BD question for primitive substitution tilings in $\R^d$
was studied in \cite{Yaar2,ACG13,Yaar1}. For an eigenvalue $\lambda$
of $M_\varrho$, write $W_\lambda=\ker\bigl((M_\varrho-\lambda I)^n\bigr)$, the general eigenspace of $\lambda$, and denote  
$\mathds{1}=(1,\ldots,1)^T$, so that
$\mathds{1}^{\perp}=\{v\in\C^n \mid \mathds{1}^Tv=0\}$.
Let $t\geq2$ be the least index for which
$W_{\lambda_t}\not\subseteq\mathds{1}^{\perp}$, when such an index exists.
It was proved in \cite{Yaar1} that the associated Delone set is BD to a scaled copy
of $\Z^d$ if $|\lambda_t|<\lambda_1^{(d-1)/d}$ and fails to be BD
if $|\lambda_t|>\lambda_1^{(d-1)/d}$ \cite{Yaar1}.
For a sufficient condition at equality, see
Theorem~1.2(III) in the corrected version of \cite{Yaar1}
(arXiv:1111.1690v3).

In dimension one, the threshold is $\lambda_1^{(d-1)/d}=1$. Our main result gives the
same threshold for BMO under strict inequality, together with a
sufficient condition for failure of BMO at equality.

\begin{theorem}\label{MainResult}
    Let $\varrho$ be a primitive substitution, and suppose that
    $t\geq2$ is the least index for which
$W_{\lambda_t}\not\subseteq\mathds{1}^{\perp}$.
For every $x\in X_\varrho$, its endpoint sequence $(c_n)_{n\in\Z}$
satisfies the following statements.

    \begin{enumerate}
        \item If $|\lambda_t| >1$, then $(c_n)$ is not BMO to an arithmetic progression.
        \item If $|\lambda_t| < 1$, then $(c_n)$ is BMO to an arithmetic progression.
        \item If $|\lambda_t|= 1$ and
        there exist $3$ consecutive vectors $v_i,v_{i+1}, v_{i+2}$ in a Jordan chain of $\lambda_t$ with $v_i \notin \mathds{1}^\perp$, then $(c_n)$ is not BMO to an arithmetic progression. 
    \end{enumerate}
\end{theorem}

The next result treats an example in which the relevant eigenvalue
is simple.

\begin{theorem}\label{thm:=1}
There is a primitive substitution with a simple eigenvalue
$\lambda_t=1$ for which every associated endpoint sequence fails
to be BMO to an arithmetic progression.
\end{theorem}

\begin{remark} ~
    \begin{itemize}
        \item 
        Note that $t=2$ generically.
        \item 
        If no index $t\geq 2$ with $W_{\lambda_t}\not\subseteq \mathds{1}^{\perp}$ exists, then $(c_n)_{n\in \Z}$ is BD to $\Z$ by \cite{Yaar1}, and therefore BMO to an arithmetic progression.
        \item 
        In the borderline case $|\lambda_t|=1$, it remains open whether there exists a primitive substitution rule (with $\lambda_t$ either simple or having a $2\times2$ Jordan block) whose sequences are BMO to an arithmetic progression, yet not BD to $\Z$.
    \end{itemize}
\end{remark}

In Section~\ref{sec:preliminaries} we recall the substitution and discrepancy estimates
used below and show that BD implies BMO. Section~\ref{sec:proof_main} proves
Theorem~\ref{MainResult}. In Section~\ref{sec:proof_example} we use a matrix of generating
functions to prove Theorem~\ref{thm:=1}.

\subsection*{Acknowledgments} 
        This work forms part of the first author's master's thesis.
The authors thank Sigrid Grepstad for introducing the second author to a related question about cut-and-project sets that led to the present study. 
The main idea for proving Lemma~\ref{lemma:tech_lemma} comes from a discussion on Math StackExchange. 
The definition of the tracking matrix (Definition~\ref{def:trackingmatrix}), a version of which appears in~\cite{BufetovSolomyak2020}, was suggested to us by a generative AI tool.
The authors also acknowledge the use of AI tools solely for minor text editing and refining existing ideas. All intellectual content and final revisions remain the sole responsibility of the authors.
        
\section{Preliminaries}\label{sec:preliminaries}

\subsection{Basic properties of sequences}
The following basic properties of sequences will be of use.

\begin{lemma}\label{necessarycond}
    Let $(b_n)$ be a sequence of numbers. If the sequence $(|b_{n+1}-b_n|)$ is bounded, then $b_n \in O(n)$. More generally, if there exists $\ell \in \mathbb{N}$ such that $(|b_{n+\ell}-b_n|)$ is bounded, then $b_n \in O(n)$. 
\end{lemma}
\begin{proof}
    If $|b_{n+1}-b_n|\le M$ for all $n\in \N$, then
    \[
    |b_n| \leq \sum_{k=1}^{n-1}|b_{k+1}-b_k| + |b_1| \leq (n-1)M + |b_1| \leq n \cdot \max\{M, |b_1|\},
    \]
    hence $b_n \in O(n)$. Similarly, if $|b_{n+\ell}-b_n| \le M$ for all $n$, setting $C = \max_{1\le i \le \ell}|b_i|$, we obtain $|b_n| \le \lfloor\frac{n}{\ell}\rfloor M + C \le nM + C$, so $b_n \in O(n)$.
\end{proof}

\begin{lemma}\label{boundedlemma}
    Let $(c_n)$ be a sequence such that $c_n \notin O(n)$. If $(b_n)$ is a sequence such that $(|c_n-b_n|)$ is bounded, then $b_n\notin O(n)$.    
\end{lemma}
\begin{proof}
    Suppose for contradiction that $b_n \in O(n)$, then there exist $M, C > 0$ such that for every $n$ we have 
    \[
    |c_n|\leq |c_n-b_n|+|b_n| \leq M+Cn \leq \tilde{C}n,
    \] 
    which contradicts $c_n \notin O(n)$.
\end{proof}

We adopt the following notation from analytic number theory \cite[p.111]{Analytic}: For a positive sequence $(b_n)$ and a nonnegative $(a_n)$, we denote by
\begin{equation}\label{eq:Omega+}
(a_n) \in \Omega_{+}(b_n),\quad \text{if }\quad \limsup_{n\to\infty}\frac{a_n}{b_n}>0.
\end{equation}
The following lemma is elementary.
\begin{lemma}\label{lem:Omega+lemma}
    Let $r\in \N$. \begin{enumerate}
        \item If $(a_n),(b_n)\notin \Omega_{+}(n^r)$ then $(a_n+b_n)\notin\Omega_{+}(n^r)$.
        \item If $(a_n)\in \Omega_{+}(n^r)$ and $(b_n)\notin\Omega_{+}(n^r)$ then $(a_n-b_n)\in\Omega_{+}(n^r)$.
    \end{enumerate}
\end{lemma}

Finally, for positive sequences $(a_n),(b_n)$, the notation $a_n \sim b_n$ means that 
\[
\lim_{n\to\infty}\frac{a_n}{b_n}=C,
\]
for a positive constant $C$.

Recall that a real integrable function $\varphi:\R\to \R$ satisfies $\varphi \in \text{BMO}(\R)$ if there exists $M_\varphi\geq0$ such that
\[
\frac{1}{|I|}\int_{I}|\varphi(t)-\varphi_I| dt\leq M_{\varphi}
\]
for all bounded intervals $I \subseteq \R$, where $\varphi_{I} =\frac{1}{|I|}\int_I\varphi(t)dt$.
The following lemma is in \cite[\S~VI, Lemma 1.1]{BMOFUNC}.
\begin{lemma}
    Let $\varphi \in \operatorname{BMO}(\R)$ and let $I$ and $J$ be a bounded intervals. If $|I|=|J|$, then there exists a constant $c\geq 0$ such that
    \[
    |\varphi_{I}-\varphi_{J}| \leq c\cdot \log\br{2+\frac{\operatorname{dist}(I,J)}{|I|}}\cdot M_{\varphi}.
    \]
\end{lemma}
As a consequence, every BMO Delone set has asymptotic density 1.
\begin{proposition}\label{prop:Asymptotic1}
    Let $D=(c_n)$ a Delone set that is in BMO, then $(c_n)$ has asymptotic density 1.
\end{proposition}
\begin{proof}
    Define
    \[
    \varphi(x)= c_{\lfloor x \rfloor}-\lfloor x \rfloor.
    \]
    Clearly, if $c_n$ is in BMO, then $\varphi \in BMO(\mathbb{R})$. Applying the above lemma for $I=[n,n+1),\:J=[0,1)$, we obtain
\[
|c_n-n|=|c_n-n-(c_0-0)|=|\varphi_{I}-\varphi_{J}| \leq c\cdot \log(2+n-1)\cdot M_{\varphi},
\]
therefore
\[
\lim_{n\to \infty} \frac{|c_n-n|}{n}=0.
\]
Let $r>0$ denote the separation constant of $D$, considering the cases $c_n\leq n$ and $c_n \geq n$, yields the following bounds 
\[
n-\frac{1}{r}\cdot |c_n-n|-1\leq \#\br{D\cap [0,n]}\leq n +\frac{1}{r}\cdot |c_n-n|+1.
\]
The same arguments applies for the interval $[-n,0)$, thus dividing by $2n$ and taking $n \to \infty$, yields
\[
\lim_{n\to \infty} \frac{\#\br{D\cap [-n,n]}}{2n}= \lim_{n\to\infty} \frac{\#\br{D\cap [-n,0)}}{2n}+\lim_{n\to\infty}\frac{\#\br{D\cap [0,n]}}{2n}=\frac{1}{2}+\frac{1}{2}=1,
\]
as required.
\end{proof}

\subsection{Substitution sequences}
    Let $\AA$ be a finite alphabet set. 
A bi-infinite sequence in the alphabet $\AA$ is denoted by $x=(x_i)_{i\in \mathbb{Z}}$, namely 
\[
x=\dots x_{-2}x_{-1}.x_0x_1x_2\dots
\]
where for all $i\in\mathbb{Z}$ we have $x_i\in\mathcal{A}$, and the role of the "decimal point" is to separate the $x_i$ with $i\geq 0 $ from those with $i<0$.
Let $\AA_n=\{a_1,\ldots,a_n\}$ and let $\AA_n^*$ be the set of
finite words on $\AA_n$, including the empty word. We write
$w=w_0\cdots w_{N-1}$ and $|w|=N$. The set of all infinite sequences (bi-infinite sequences) is denoted by    $\mathcal{A}_n^{\mathbb{N}}\:\:\:\left(\mathcal{A}_n^\mathbb{Z}\right)$.

    A \emph{substitution rule} is a function $\varrho:\mathcal{A}_n\to \mathcal{A}_n^*$. Such a rule can be extended to $\varrho:\mathcal{A}_n^*\to \mathcal{A}_n^*$ and also to $\varrho: \mathcal{A}_n^{\mathbb{Z}}\to \mathcal{A}_n^{\mathbb{Z}}$ by applying $\varrho$ to each letter, e.g., $$\varrho(a_1a_2a_1a_2)=\varrho(a_1)\varrho(a_2)\varrho(a_1)\varrho(a_2).$$

    Given a substitution rule $\varrho$, we define the \emph{substitution matrix} by
    \[
    [M_\varrho]_{ij}= \#\{a_i \text{ in }\varrho(a_j)\} \in \mathcal M_{n\times n}(
    \N).
    \]

 A non-negative matrix $M\in \mathcal M_{n\times n}(\R)$ is called irreducible if, for each index pair $(i,j)$, there is an integer $k\in \N$ such that $(M^k)_{ij}>0$. Moreover, $M$ is primitive if some $k\in \mathbb{N}$ exists such that $(M^k)_{ij}>0$ for all $(i,j)$.
 
    A substitution rule $\varrho$ on a finite alphabet $\mathcal{A}_n$ is called \emph{irreducible}  (\emph{primitive}) if $M_\varrho$ is irreducible (primitive).

\begin{definition}
    Given $\varrho$ a primitive substitution rule, an \emph{$\ell$-word} is a word of the form $\varrho^\ell (a_i)$ for $a_i\in\AA_n$.
    A word $w$ is called \emph{legal} if it is a subword of an $\ell$-word, for some $\ell\geq 0$. Denote all the legal words by $\mathcal{A}_n^*(\varrho)$
\end{definition}
\noindent

\begin{definition}
    The space of legal sequences is defined as
    \[
     X_{\varrho}= \left\{ x\in\mathcal{A}_{n}^{\mathbb{Z}}\,:\,\forall v\,\text{finite subword of } x \,\:,v\in\mathcal{A}_{n}^{*}(\varrho) \right\}.
    \]
\end{definition}
\noindent
It is well-known that for a primitive substitution $\varrho$ the space $X_{\varrho}$ is nonempty \cite{Robinson-2004}, that every legal word occurs in every
$x\in X_\varrho$, and that $(X_{\varrho},\operatorname{shift})$ is a minimal subsystem of $(\mathcal{A}_n^\mathbb{Z},\operatorname{shift})$, see \cite{LagariasPleasants-2003} and \cite{Solomyak}.

\subsection{BD implies BMO}
The following elementary proposition is crucial for our discussion. 

\begin{proposition}\label{prop:BDImpliesBMO}
    Let $D\subseteq \R$ be a Delone set, that is $D=(c_n)_{n\in \mathbb{Z}}$, a strictly increasing sequence. Suppose that $(c_n)$ is BD to $\mathbb{Z}$, then $(c_n)$ is BMO to an arithmetic progression.
\end{proposition}
The proposition follows from the lemma below.
\begin{lemma}
    Let $(c_n)_{n\in \Z}$ be a strictly increasing sequence with $c_0=0$ and let $\varsigma:\Z \to \Z$ be a bijection. If there exists $M>0$ such that
    \begin{equation}\label{eq:BD_to_BMO_lemma1}
    \forall n\in N:\quad|c_{\varsigma(n)}-n|\leq M
    \end{equation}    
    Then there exists $M^\prime$ such that
    \[
    \forall n\in N:\quad |c_n -n|\leq M^\prime.
    \]
\end{lemma}
\begin{proof}
    We may assume that $M \in \mathbb{N}$. First, we show that for all $n\in \mathbb{N}$ we have 
    \begin{equation}\label{eq:BD_to_BMO_lemma2}
    \varsigma(n+2M)\geq \varsigma(n).
    \end{equation}    
    Assume toward contradiction that $\varsigma(n)>\varsigma(n+2M)$ for some $n\in\N$. Applying \eqref{eq:BD_to_BMO_lemma1} yields
    \[
    c_{\varsigma(n+2M)}-n-2M < c_{\varsigma(n)}-n-2M \leq -M,
    \]
    a contradiction. Also by \eqref{eq:BD_to_BMO_lemma1}, 
    \begin{equation}\label{eq:BD_to_BMO_lemma3}
    \forall n>M: \quad c_{\varsigma(n)}> 0,
    \quad
    \text{and}
    \quad
    \forall n<-M: \quad c_{\varsigma(n)}< 0.        
    \end{equation}

    Next, we prove that the sequence $|\varsigma(n)-n|$ is bounded. First, we prove an upper bound for $\varsigma(n)-n$. On one hand, if $n\geq0$ we may assume that $\varsigma(n)\geq0$. In that case, set $I:=\varsigma^{-1}(\{0,\dots ,\varsigma(n)\})$, then for all $k \in I$ we have 
    \[
    0\leq\varsigma(k)\leq \varsigma(n).
    \]
    This imply that $k\leq n+2M$, by \eqref{eq:BD_to_BMO_lemma2}, and $k\geq -M$, by \eqref{eq:BD_to_BMO_lemma3} and by the facts that $(c_n)$ is strictly increasing and $c_0=0$. Therefore,
    \[
    \varsigma^{-1}(\{0,\dots ,\varsigma(n)\})\subseteq \{-M,\dots ,n+2M\},
    \]
    and hence
    \[
    \varsigma(n)+1\leq n+3M+1,
    \]
    which implies that 
    \begin{equation}\label{eq:BD_to_BMO_lemma4}
        \varsigma(n)-n\leq 3M
    \qquad 
   (n\ge 0).
    \end{equation}
    On the other hand, if $n<-3M$, again using \eqref{eq:BD_to_BMO_lemma2}, \eqref{eq:BD_to_BMO_lemma3}, the monotonicity of $(c_n)$ and $c_0=0$, we have
    \[
   \varsigma( \{n+2M,\dots ,-M-1\})\subseteq \{\varsigma(n),\dots ,-1\}.
    \]
    Hence
    \[
    -n-3M\leq -\varsigma(n),
    \]
    and therefore
    \begin{equation}\label{eq:BD_to_BMO_lemma5}
    \varsigma(n)-n\leq 3M \qquad (n<-3M).
    \end{equation}
    Repeating the above procedure with $n\le 0$ and then with $n>3M$, one obtain the following lower bound for $\varsigma(n) - n$ (in parallel to \eqref{eq:BD_to_BMO_lemma4} and \eqref{eq:BD_to_BMO_lemma5}),
    \begin{equation}
        \begin{aligned}
        & -3M\le \varsigma(n)-n
    \qquad 
   (n\le 0),
        \\
        & -3M \le \varsigma(n)-n \qquad (n>-3M).
    \end{aligned}
    \end{equation}
    Setting 
    \[
    K :=\underset{-3M\leq i\leq 3M}{\max}\{|\varsigma(i)-i|\}\cup\{3M\}.
    \]
    We obtain that for all $n\in \mathbb{Z}$ we have
    \[
    |\varsigma(n)-n|\leq K.
    \]
    To complete the proof, let $n\in \mathbb{Z}$. There exists $k\in \mathbb{Z}$ such that $\varsigma(k)=n$, therefore we have,
    \[
    |c_n-n| = |c_{\varsigma(k)}-\varsigma(k)|\leq |c_{\varsigma(k)}-k|+|\varsigma(k)-k|\leq M+K.
    \]
    Define $M^\prime :=M+K$ and we are done.
    
\end{proof}
 
\begin{proof}[proof of Proposition \ref{prop:BDImpliesBMO}]
    We may assume that $c_0=0$, by replacing the sequence $(c_n)$ by $(c_n-\beta)$, for a constant $\beta$.
    If $D \subseteq \R$ is a Delone set that is BD to $\Z$, then there exists a bijection $\Psi : \Z \to D$ such that
\[
\sup_{n\in \Z} |\Psi(n)-n|<\infty.
\]
    Thus $\br{\Psi(n)}_{n\in \Z}$ is $\br{c_{\varsigma(n)}}_{n\in \Z}$ for some bijection $\varsigma : \Z \to \Z$. By the previous lemma, there exists $M^\prime>0$ such that
    \[
    \absolute{c_n -n}\leq M' 
    \]
    for all $n\in \Z$. Then for every  $n,m\in \Z$ with $n<m$ we have
    \begin{align*}
    &\frac{1}{m-n}\sum_{k=n}^{m-1}\absolute{c_k-k-\frac{\sum_{k=n}^{m-1}c_k-\sum_{k=n}^{m-1}k}{m-n}} \leq 
    \\
    &\frac{1}{m-n}\br{\sum_{k=n}^{m-1}\absolute{c_k-k}+\sum_{k=n}^{m-1}\absolute{\frac{\sum_{k=n}^{m-1}c_k-\sum_{k=n}^{m-1}k}{m-n}}}\le
    \\
    &\frac{1}{m-n}\sum_{k=n}^{m-1}M'+\frac{1}{m-n} \sum_{k=n}^{m-1}\absolute{\frac{\sum_{k=n}^{m-1}\absolute{c_k-k}}{m-n}}\le  
    \\
    & M' + \sum_{k=n}^{m-1}\frac{1}{m-n}\sum_{k=n}^{m-1}\frac{\sum_{k=n}^{m-1}M'}{m-n}=2M'.
    \end{align*}
\end{proof}

On the other hand, we note that, just as BMO functions need not be bounded, BMO for sequences does not imply BD. 
\begin{lemma}\label{lem:BMO_but_not_BD}
The sequence $c_n=n+\log(1+\absolute{n})$ is in BMO, but not BD to $\Z$.     
\end{lemma}
\begin{proof}
Write  $f_n=\log(1+|n|)$ and
$c_n=n+f_n$. The successive gaps lie in
$[1-\log 2,1+\log 2]$, and $c_n/n\to1$ as $n\to\pm\infty$.
Thus the endpoint set is Delone of density one. Since $f_n$ is
unbounded, $(c_n)$ is not BD to $\Z$.

To see that $(f_n)\in BMO$, note that
\[
 S_N:=\sum_{j=1}^{N}\log(N/j)
 \le\int_0^N\log(N/t)\,dt=N.
\]
For an interval $I$ of $N$ indices, put $B=\max_{n\in I} f_n$.
If $I$ is on one side of zero, the values of $1+|n|$ on $I$ are
$a+1,\ldots,a+N$ for some $a\ge0$. Since
$(a+N)/(a+j)\le N/j$, we have $\sum_{n\in I}(B-f_n)\le S_N$.
If $I$ crosses zero, put $R=\max_{n\in I}(1+|n|)\le N$.
Each integer from $1$ to $R$ occurs at most twice among these
values, giving $\sum_{n\in I}(B-f_n)\le2S_R\le2N$.
Writing $f_I=\frac{1}{N}\sum_{i\in I}f_i$, we obtain that $B\ge f_n,f_I$, and by the triangle inequality $|f_n-f_I|\le (B-f_n)+(B-f_I)$. Since the average of $B-f_n$ over $I$ is $B-f_I$, we obtain that 
\[
 \frac1N\sum_{n\in I}|f_n-f_I|
 \le \frac2N\sum_{n\in I}(B-f_n)\le4 .
\]    
\end{proof}

\subsection{Discrepancy estimates}
Let $\varrho$ be a primitive substitution rule on a finite alphabet $\mathcal{A}_n$, we will denote our alphabet as $\{a_1,\dots ,a_n\}$, and sometimes as $\{a(1),\dots ,a(n)\}$. 

Let $M_{\varrho} \in \mathcal M_{n\times n}(\mathbb{N})$ be the substitution matrix. Denote by $\absolute{\lambda_1}\ge \absolute{\lambda_2}\ge \ldots\ge \absolute{\lambda_n}$ the eigenvalues of $M_\varrho$ and by $B=(v_1,\ldots,v_n)$ a corresponding basis of generalized eigenvectors. Since $M_\varrho$ is primitive, according to Perron Frobenius theorem, $\lambda_1>\absolute{\lambda_2}$, and $v_1$ has strictly positive entries. Furthermore, $\spn(v_2,\ldots,v_n)\cap \R^n_{\ge 0} = \{0\}$ (see \cite[26.1.4(d)]{Hogben}), where $\R^n_{\ge 0}$ denotes the positive cone of all vectors with nonnegative entries.    

By the definition of $M_\varrho$, for any $e_i$ in the standard basis of $\R^n$, the vector $M_\varrho e_i$ is the $i$'th column of $M_\varrho$, whose $j$'th entry is the number of appearances of $a_j$ in $\varrho(a_i)$. This idea extends linearly to any vector of entries in $\mathbb{N}$ and thus allows us to count the number of letters of each type in large regions. Explicitly, for any $k\in\mathbb{N}$, the $j$'th entry of $M_\varrho^k e_i$ is the number of appearances of the letter $a(j)$ in $\varrho^k(a_i)$, namely after $k$ consecutive substitutions. Therefore, if we write e.g. $e_i$ as a linear combination of the Jordan basis of $M_\varrho$, we obtain that
\begin{equation}\label{eq:JordanBasis}
    e_i = \sum_{j=1}^n\beta_jv_j, \quad \text{where} \: \beta_1\neq 0.
\end{equation}
This follows from $\text{Span}(v_2,\ldots,v_n)\cap \mathbb{R}^n_{\ge 0}=\{0\}$. Then, 
for every $k\in\mathbb{N}$ we have 
\begin{equation}\label{eq:v_1=frequncies}
M_\varrho^ke_i = \sum_{j=1}^n\beta_j M_\varrho^kv_j. 
\end{equation}
For every $j\geq 2$, we have $\lambda_1^{-k}M_\varrho^k v_j\to 0$,
since $|\lambda_j|<\lambda_1$. Hence
$\lambda_1^{-k}M_\varrho^k e_i\to\beta_1v_1$. Dividing by the
total number of letters, we see that the frequency of $a_j$ in
$\varrho^k(a_i)$ tends to $v_1(j)/\norm{v_1}_1$.
Note that the same frequency holds in every $x\in X_\varrho$. Indeed, fix $k$.
Every sufficiently long block of $x$ is a concatenation of complete
$k$-words apart from two end pieces, each of length at most
$\max_i|\varrho^k(a_i)|$. As the block length tends to infinity,
the proportion occupied by these end pieces tends to zero.
Since the frequency of $a_j$ in $\varrho^k(a_i)$ tends to
$v_1(j)/\norm{v_1}_1$ uniformly over the finitely many $i$,
letting $k\to\infty$ gives the claim.

Let $u_1 = (u_1(1),\ldots,u_1(n))$ be the left eigenvector of $M_\varrho$ that corresponds to $\lambda_1$. Clearly, $u_1$ also has strictly positive entries. It easily follows from the definition of $M_\varrho$ that we may attach an interval of length $u_1(j)$ to the letter $a_j$ to obtain from $\varrho$ a geometric substitution rule, with dilation factor $\xi = \lambda_1$. That is, the entries of $u_1$ are the lengths of the intervals attached to the letters in $\AA_n$, up to scaling. 

Given the above, one shows that the density of a sequence $x = (s_n) \in X_{\varrho}$ is given by: 
\[\frac{\sum_{i=1}^n v_1(i)}{\sum_{i=1}^n v_1(i)u_1(i)} = \frac{\inner{\mathds{1}}{v_1}}{\inner{u_1^T}{v_1}},\]
where $\mathds{1} = (1,\ldots,1)^T$. 
We normalize $v_1$ and $u_1$ so that  
\begin{equation}\label{eq:normalization}
    \inner{\mathds{1}}{v_1} = 1 \quad \text{and} \quad  \inner{u_1^T}{v_1} = 1.
\end{equation}
 So $v_1$ is the vector of asymptotic frequencies of the letters and $u_1$ is the vector of lengths of intervals attached to them, such that the resulting sequence is of density one.

Wherever $M_\varrho$ is primitive, for every $x\in X_{\varrho}$ and every $k\in\mathbb{N}$ there is a tiling $x_k$, by tiles that are the tiles of $x$ dilated by $\xi^k$, such that $(\xi^{-1}\varrho)^k(x_k)=x$ (see \cite{Robinson-2004}). That is, if the subdivision rule is applied without inflating $k$ times on $x_k$, we will get $x$. Tiles of $x_k$ are called \emph{super-tiles of order $k$} for $x$. The interval that a super-tile $J$ covers is called the \emph{support of $J$} and is denoted $\text{supp}(J)$. So as explained above, for any $k\in\mathbb{N}$, the $j$'th entry of $M_\varrho^k e_i$ is the number of appearances of the tile of type $j$ that we see after $k$ substitutions on a tile of type $i$. Thus, for such super-tiles $\text{supp}(\varrho^k(a_i))$, represented by $M_\varrho^k e_i$, the number of intervals/tiles/points that form the sequence in them is given by 
\begin{equation}\label{eq:NumofTiles}
    \#^k(a_i):= \inner{M_\varrho^k e_i}{\mathds{1}},
\end{equation}
and the length of the super-tile is \begin{equation}\label{eq:Length}
    |I_{\varrho^{k}(a_i)}|:=\inner{M^k_\varrho e_i}{u_1^T}
\end{equation} 

Given a tiling $\tau$ of $\R$, let $\Lambda_\tau$ be the set of
left endpoints of its tiles. For $x<y$, the \emph{discrepancy of an interval} is defined by
\begin{equation}\label{eq:disc}
    \disc[x,y)=(y-x)-\#(\Lambda_\tau\cap[x,y)).
\end{equation}

One can show that $\disc$ is additive, that is, if $x<z<y$ then
\begin{equation}\label{eq:DiscisAdditive}
    \disc[x,y)= \disc[x,z)+\disc[z,y).
\end{equation}

As explained above, for a finite word $w$ in a substitution tiling, one can attach an interval $I_w$, which is the support of $w$, and thus define 
\begin{equation}\label{eq:disc_of_word}
\disc(w)=|I_w|-|w|.
\end{equation}
Under the normalization assumption in \eqref{eq:normalization}, the \emph{discrepancy of the supertile} $\varrho^k(a_i)$ is
\[
\disc(\varrho^k(a_i)) = \inner{M^k_\varrho e_i}{u_1^T} - \inner{M^k_\varrho e_i}{\mathds{1}} = \inner{M^k_\varrho e_i}{u_1^T - \mathds{1}}.
\]
Note that for any $j\neq 1$ we have $\inner{v_j}{u_1^T} =0$. 
Indeed, choosing $q$ such that $(M_\varrho-\lambda_j I)^qv_j=0$,
we obtain
\[
    0=u_1(M_\varrho-\lambda_j I)^qv_j
     =(\lambda_1-\lambda_j)^q u_1v_j.
\]

So using \eqref{eq:v_1=frequncies}, and since we have normalized so that $\inner{v_1}{u_1^T} = \inner{v_1}{\mathds{1}} = 1$, we obtain that 
\begin{equation}\label{eq:disc_rho^k}
    \disc(\varrho^k(a_i)) = -\sum_{j=2}^n\beta_j \inner{M_{\varrho}^kv_j }{\mathds{1}}.
\end{equation}

Recall that a Jordan chain of length $r$, of an eigenvalue $\lambda$, of a matrix $M$ is a sequence $(w_1,\ldots,w_r)$ that satisfies 
\[
(M-\lambda I)w_1=0, \qquad \forall\:\: 2\le j \le r: \quad (M-\lambda I)w_j=w_{j-1}.
\]
For each $i\in \{1,\dots ,n\}$ we denote by $v_{j_i}$ the last vector in the Jordan chain (in $B$) containing $v_i$, and let 
\begin{equation}\label{eq:Jordancounting}
    m_i = 1+\min\{l\in \N : (M-\lambda I)^lv_{j_i} \notin\spn\{v_{i+1},\ldots,v_{j_i}\}\},
\end{equation}
with the convention that $m_i=1$ in the case that $v_i=v_{j_i}$. That is, $m_i$ is the length of the chain of $v_i$ counting from $v_i$ to the end of the chain.

The following lemma can be found in \cite[Lemma 2.5]{Yaar1}.
\begin{lemma}\label{lemma:disclemma}
    Given a primitive substitution rule $\varrho$, with a substitution matrix $M_{\varrho}$, let $t\geq 2 $ be the minimal index such that $W_{\lambda_t}\not \subseteq\mathds{1}^{\perp}$, and let 
    \begin{equation}\label{eq:maxchain}
            m= \max\{m_i: v_i\in W_{\lambda_t}, \text{ and }v_i\notin \mathds{1}^{\perp}\},
    \end{equation}
    where $m_i$ are as in \eqref{eq:Jordancounting}. Assume $|\lambda_t|\geq 1$, then there exists $1\le j\le n$ so that 
        \[
        \absolute{\disc(\varrho^k(a_j))}\in \Omega_{+}\br{|\lambda_t|^k\cdot k^{m-1}}.
        \]
        \end{lemma}

Fix a letter $a_i$ and write $w=\varrho^k(a_i)$ and $N=|w|$.
Place the corresponding supertile with its left endpoint at the origin,
and denote its successive tile boundaries by $0=c_0<c_1<\cdots<c_N$.
Thus $\varrho_R^k(a_i)=\{c_1,\ldots,c_N\}$ is the set of right
endpoints of its tiles. Since the first $n$ tiles have total length
$c_n$, we have
\begin{equation}\label{eq:c_n-n}
    \disc[0,c_n)=c_n-n, \qquad 1\leq n\leq N.
\end{equation}
Consequently,
\begin{equation}\label{eq:sumofdiscs}
    \sum_{\beta\in\varrho_R^k(a_i)}\disc[0,\beta)
    =\sum_{n=1}^{N}(c_n-n).
\end{equation}
We denote the mean of these discrepancies by
\begin{equation}\label{eq:Mean}
    \Mean_k(a_i)=\frac{1}{N}\sum_{n=1}^{N}(c_n-n).
\end{equation}

\section{Proof of the Main Result}\label{sec:proof_main}
In what follows, in order to show that the substitution sequence is not BMO to an arithmetic progression, we focus on words of the form $\varrho^k(a_i)$ for $k\in \mathbb{N}$. By the minimality of $X_{\varrho}$, every word of that form is contained in any $x \in X_{\varrho}$. So proving that the sequence 
\[
\left(
  \frac{1}{|\varrho^k(a_i)|}
  \sum_{n=1}^{|\varrho^k(a_i)|}
  \left|c_n-n-\Mean_k(a_i)\right|
\right)_{k\in\N},
\]

is not bounded implies that \eqref{eq:BMO} fails for every $x\in X_{\varrho}$. Abusing terminology, we say in these cases, that the finite sequence $\varrho^k(a_i)$ \emph{is not BMO to an arithmetic progression}.

\begin{lemma}\label{obslemma}
    Let $\varrho$ be a primitive substitution rule. Let $\lambda_1 >|\lambda_2|\geq \dots \geq|\lambda_n|$ be the eigenvalues of $M_\varrho$. Assume that there exists $1\leq i_0\leq n$ such that $\Mean_{k}(a_{i_0}) \notin O(k)$ (see \eqref{eq:Mean}). Define $\varphi : \AA_n\to \AA_n$ by $\varphi(a_i)= (\varrho(a_i))_0$. Then at least one of the following holds:
    \begin{enumerate}
        \item There exist $1 \leq i_1,i_2 \leq n$ such that $\varphi(a_{i_1})=a_{i_2}$ and 
        \begin{equation}\label{eq:unbounded_mean_diff}
        |\Mean_{k+1}(a_{i_1})-\Mean_{k}(a_{i_2})| \quad \text{is unbounded.}
        \end{equation}
        \item Let $I = \{i \in \{1,\dots,n\} \mid \Mean_{k}(a_i)_k \notin O(k)\}$. Then there exists $1 \leq \ell \leq |I|$ and $j \in I$ such that 
        \[
        \varphi^{\ell}(a_j) = a_j.
        \]
    \end{enumerate}
\end{lemma}
\begin{proof}
    If (1) holds, we are done. Otherwise, in particular, for all $i\in I$, 
    \[
    |\Mean_{k+1}(a_i)-\Mean_{k}(\varphi(a_i))|
    \]
    is bounded. By our assumption, $I \neq \emptyset$. Since $\Mean_{k+1}(a_i) \notin O(k)$ for each $i\in I$, Lemma \ref{boundedlemma} implies that $\Mean_k(\varphi(a_i)) \notin O(k)$, and thus $\varphi(a_i) \in \{a_m \mid m\in I\}$. 
    
    Fix $i_0 \in I$. By the pigeonhole principle, the sequence of $|I|+1$ elements 
    \[
    \{a_{i_0}, \varphi(a_{i_0}),\dots ,\varphi^{|I|}(a_{i_0})\} \subseteq \{a_i \mid i\in I\}
    \]
    must contain a repetition. Hence, there exist $0 \leq n_1 < n_2 \leq |I|$ such that
    \[
    \varphi^{n_1}(a_{i_0})=\varphi^{n_2}(a_{i_0})\implies \varphi^{n_2-n_1}(\varphi^{n_1}(a_{i_0})) =\varphi^{n_1}(a_{i_0}).
    \]
    Setting $a_j = \varphi^{n_1}(a_{i_0})$ (so $j\in I$) and $\ell = n_2-n_1$, we have $\varphi^{\ell}(a_j)=a_j$, as required.
\end{proof}

\begin{proposition}\label{sufficientconditionfornotBMO}
    Let $\varrho$ be a primitive substitution rule with substitution matrix $M_\varrho$ and eigenvalues $\lambda_1 >|\lambda_2|\geq \dots \geq|\lambda_n|$. If there exists $1\leq i_0\leq n$ such that $\Mean_{k}(a_{i_0}) \notin O(k)$, then there exists $1 \leq j_0\leq n$ such that the sequence arising from $\varrho^k(a_{j_0})$ is not BMO to an arithmetic progression.
\end{proposition}
\begin{proof}
    Since $\Mean_k(a_{i_0})\notin O(k)$, either (1) or (2) of Lemma \ref{obslemma} holds.
        On one hand, if (1) holds, let $1 \leq i_1,i_2\leq n$ be the indices such that \eqref{eq:unbounded_mean_diff} holds. By \eqref{eq:JordanBasis} and \eqref{eq:NumofTiles} we have $|\varrho^{k+1}(a_{i_1})| \sim \lambda_1^{k+1}$ and $|\varrho^{k}(a_{i_2})| \sim \lambda_1^k$, therefore,
        \[
        \lim_{k \to \infty} \frac{|\varrho^{k}(a_{i_2})|}{|\varrho^{k+1}(a_{i_1})|} = C > 0.
        \]
        Let $M>0$. Choose $k\in \mathbb{N}$ large enough such that
        \begin{equation}\label{eq:UnboundedMeans}
            \begin{aligned}
             \frac{|\varrho^k(a_{i_2})|}{|\varrho^{k+1}(a_{i_1})|} & \geq \frac{C}{2} \quad  \text{and} \\    |\Mean_{k+1}(a_{i_1})-\Mean_{k}(a_{i_2})|& > K := \max\left\{\frac{8}{C} M,\, 4M\right\}.
        \end{aligned}
        \end{equation}
        Since $\varphi(a_{i_1}) = a_{i_2}$, the word $\varrho^{k+1}(a_{i_1})$ begins with $\varrho^k(a_{i_2})$. Let $c_n$ be the sequence corresponding to $\varrho^{k+1}(a_{i_1})$ and $d_n = c_n - n$ for $1\le n < |\varrho^{k+1}(a_{i_1})|$. By applying the triangle inequality on \eqref{eq:UnboundedMeans} for each $d_n$ we have
        \[
        |d_n - \Mean_{k}(a_{i_2})| > \frac{K}{2} \quad \text{or} \quad |d_n - \Mean_{k+1}(a_{i_1})|> \frac{K}{2}.
        \]
        If at least half of the indices $n \in \{1, \dots, |\varrho^k(a_{i_2})|\}$ satisfy the first condition, then
        \[
        \frac{1}{|\varrho^{k}(a_{i_2})|} \sum_{n=1}^{|\varrho^{k}(a_{i_2})|} |d_n - \Mean_{k}(a_{i_2})| > \frac{1}{2} \cdot \frac{K}{2} = \frac{K}{4} \geq M.
        \]
        If at least half satisfy the second condition, then
        \begin{align*}
        &\frac{1}{|\varrho^{k+1}(a_{i_1})|}\sum_{n=1}^{|\varrho^{k+1}(a_{i_1})|} |d_n -\Mean_{k+1}(a_{i_1})| 
        \geq 
        \\ & \frac{1}{|\varrho^{k+1}(a_{i_1})|}\sum_{n=1}^{|\varrho^{k}(a_{i_2})| } |d_n -\Mean_{k+1}(a_{i_1})|
        > \\ & \frac{1}{2} \cdot \frac{|\varrho^{k}(a_{i_2})|}{|\varrho^{k+1}(a_{i_1})|} \cdot \frac{K}{2} \geq \frac{K}{4}\cdot \frac{C}{2} = \frac{KC}{8} \geq M.
        \end{align*}
        This shows that either $\varrho^{k}(a_{i_2})$ or $\varrho^{k+1}(a_{i_1})$ is not BMO to an arithmetic progression.
        
        On the other hand, if (2) holds, let $i\in I$ and $\ell \in \mathbb{N}$ satisfy $\varphi^\ell(a_i)=a_i$. Recall that 
        \[
        \lim_{k\to \infty} \frac{|\varrho^{k-\ell}(a_i)|}{|\varrho^{k}(a_i)|}=\frac{1}{\lambda_1^{\ell}}>0,
        \]
        and by Lemma \ref{necessarycond}, the sequence $\br{|\Mean_{k}(a_i)- \Mean_{k-\ell}(a_i)|}_{k\in \N}$ is unbounded. Repeating the same arguments as in case (1) shows that the sequence from $\varrho^k(a_i)$ is not BMO to an arithmetic progression.
\end{proof}

Note that we can view a substitution rule on $\AA_n$ as $n$ finite sequences $\br{s_{p}^{(i)}}$ of indices, each $\br{s_{p}^{(i)}}$ is of length $\ell_i$ for $1\leq i \leq n$, and  $\br{s_{p}^{(i)}}\in \{1,\dots ,n\}^{\ell_i}$. Explicitly, if we have $\varrho(a(1))=w$ for $w\in \AA_n^{*}$, then take $\ell_1=|w|$ and set $\br{s_{p}^{(1)}}$ to be a sequence of length $|w|$ such that $s_{p}^{(1)}$ is the index of the $p$'th letter of  $\varrho(a_1)$. 

\begin{proposition}\label{CancelledMeanCase}
    Let $\varrho$ be a primitive substitution rule. Suppose  that there exists $1\leq i \leq n$ such that $|\disc(\varrho^{k}(a_{i}))| \in  \Omega_{+}(k^2)$ (see \eqref{eq:Omega+}). If $|\Mean_{k}(a_j)| \in O(k)$ for all $1\leq j \leq n$, then every sequence that arises from $\varrho$ is not BMO to an arithmetic progression.
\end{proposition}
\begin{proof}
    Let $I \subseteq \{1,\dots,n\}$ be the set of indices $i$ satisfying $\absolute{\disc(\varrho^k(a_i))}\in \Omega_{+}(k^2)$. By primitivity, there exists $1\leq i_0 \leq n$ such that $\varrho(a(i_0))$ contains a letter from $I$. 
    Moreover, there exists $r\ge 1$ for which there is a minimal index $j_0$, such that the $j_0$ letter in $\varrho^r(a_{i_0}) = a\br{s_1^{(i_0)}} \dots a\br{s_{\ell_{i_0,r}}^{(i_0)}}$ is in $I$, and $j_0 < \ell_{i_0,r}$ (namely, the $j_0$ letter is not the last letter). Without loss of generality and in order to simplify the argument, we assume that $r=1$. That is, the $j_0$ letter in $\varrho(a_{i_0})= a\br{s_1^{(i_0)}} \dots a\br{s^{(i_0)}_{\ell_{i_0}}}$ is in $I$, and $j_0<\ell_{i_0}$.  
    Since $j_0 < \ell_{i_0}$, for every $k\in \mathbb{N}$, we view $\varrho^k(a_{i_0})$ as
    \[
    \varrho^{k}(a_{i_0}) = \varrho^{k-1}\br{a\br{s_1^{(i_0)}}}\dots \varrho^{k-1}\br{a\br{s_{j_0}^{(i_0)}}}\varrho^{k-1}\br{a\br{s_{j_0+1}^{(i_0)}}}\dots
    \]
    Notice that by \eqref{eq:DiscisAdditive} and \eqref{eq:disc_of_word} we have
    \begin{equation}\label{eq:additivedisc}
        \begin{aligned}
        &\absolute{\disc\br{\varrho^{k-1}\br{a\br{s_1^{(i_0)}}}\dots \varrho^{k-1}\br{a\br{s_{j_0}^{(i_0)}}}} }  =  \\ & \absolute{\sum_{p=1}^{j_0}\disc\br{\varrho^{k-1}\br{a\br{s_{p}^{(i_0)}}}}}   \ge \\&\absolute{\disc\br{\varrho^{k-1}\br{a\br{s_{j_0}^{(i_0)}}}}} - \sum_{p=1}^{j_0-1}\absolute{\disc\br{\varrho^{k-1}\br{a\br{s_{p}^{(i_0)}}}}}.
    \end{aligned}
    \end{equation}
    Denote $g(k) := \sum_{p=1}^{j_{0}}\disc\br{\varrho^{k-1}\br{a\br{s_{p}^{(i_0)}}}}$, since the first term in the above expression is in $\Omega_{+}(k^2)$, by Lemma \ref{lem:Omega+lemma} we have that $|g(k)|\in \Omega_{+}(k^2)$.

    Let $L$ be the length of the word 
    \[
    w_k:=\varrho^{k-1}\br{a\br{s_1^{(i_0)}}}\dots \varrho^{k-1}\br{a\br{s_{j_0}^{(i_0)}}}.
    \]
    Let $c_n$ and $d_n$ be the finite sequences corresponding to the words $\varrho^k(a_{i_0})$ and $v_k:=\varrho^{k-1}\br{a\br{s_{j_0+1}^{(i_0)}}}$ respectively.  Then
    \[
    d_{n}+c_L=c_{n+L} \quad \text{and}\quad 
    g(k)=c_L-L.
    \]
    Therefore,     \begin{equation}\label{eq:shiftingsequence}
        c_{n+L}-n-L = d_n-n+g(k), \quad 1 \le n < |v_k|.
    \end{equation}
    
    We may assume that for every $k\in \N$, we have
    \begin{equation}\label{eq:v_k}
        \frac{1}{|v_k|}\sum_{n=1}^{|v_k|}\absolute{d_n-n-\Mean_{k-1}\br{a\br{\br{s_{j_0+1}^{(i_0)}}}}} \leq M,
    \end{equation}
    for an absolute constant $M$, otherwise, we are done.
    
    Therefore,
    \begin{align*}
    &\frac{1}{|\varrho^{k}(a_{i_0})|}\sum_{n=1}^{|\varrho^{k}(a_{i_0})|}|c_n-n-\Mean_{k}(a_{i_0})| 
    \stackrel{\text{\eqref{eq:shiftingsequence}}}\geq
    \\ & \frac{1}{|\varrho^{k}(a_{i_0})|}\sum_{n=1}^{|v
    _k|}|d_n-n+g(k)-\Mean_{k}(a_{i_0})| \geq
    \\ & \frac{1}{|\varrho^{k}(a_{i_0})|}\sum_{n=1}^{|v
    _k|}\br{|g(k)|-|d_n-n|-|\Mean_{k}(a_{i_0})|} \stackrel{\text{\eqref{eq:v_k}}}\ge
    \\ & 
    \frac{|v_k|}{|\varrho^{k}(a_{i_0})|} \left( |g(k)| - M -\absolute{\Mean_{k-1}\br{a\br{s_{j_0+1}^{(i_0)}}}} - |\Mean_{k}(a_{i_0})| \right).
    \end{align*}
    It follows from \eqref{eq:v_1=frequncies} that $\frac{|v_k|}{|\varrho^{k}(a_{i_0})|} \to C > 0$. Since $|g(k)| \in \Omega_{+}(k^2)$, and by assumption $\absolute{\Mean_{k-1}\br{a\br{s_{j_0+1}^{(i_0)}}}} , |\Mean_{k}(a_{i_0})|\in O(k)$, we have a subsequence that tends to infinity as $k\to\infty$. Thus, the sequence is not BMO.
    
\end{proof}

We are now ready to prove the main result.

\begin{proof}[Proof of Theorem \ref{MainResult}]
    \begin{enumerate}
        \item If there is a letter $a_{i_0}$ such that $\Mean_k(a_{i_0}) \notin O(k)$, then by Proposition \ref{sufficientconditionfornotBMO} the assertion holds. Otherwise, by Lemma \ref{lemma:disclemma} we have $ |\disc(\varrho^k(a_{j_0}))|\in \Omega_{+}(|\lambda_t|^k)$ for some letter $a_{j_0}$, and Proposition \ref{CancelledMeanCase} completes the proof.
        \item By \cite{Yaar1}, the sequence $(c_n)$ is BD, and by Proposition \ref{prop:BDImpliesBMO} it is also BMO to an arithmetic progression.
        \item If there exists $i_0$ such that $\Mean_{k}(a_{i_0})\notin  O(k)$, Proposition \ref{sufficientconditionfornotBMO} applies, and we are done. Otherwise, by our assumption in the statement of the theorem, $m\ge 3$, where $m$ is as in \eqref{eq:maxchain}. Thus, by Lemma \ref{lemma:disclemma}, there exists a letter $a_{j_0}$ such that $|\disc(\varrho^{k}(a_{j_0}))|\in \Omega_{+}(k^{m-1})$. Hence, Proposition \ref{CancelledMeanCase} completes the proof.
            \end{enumerate}
\end{proof}

        \section{Non-BMO example without Jordan blocks}\label{sec:proof_example}
         In this section we deal with the case $|\lambda_t|=1$, proving Theorem \ref{thm:=1}. 
         It is known that there exist substitution rules with $|\lambda_t|=1$ that give rise to periodic sequences, which are in particular in BMO, e.g.
         \[
         \varrho(a) = b\quad ,\quad \varrho(b)=aba.
         \]

         This section is dedicated to developing a new method to deal with the delicate computations in the case $|\lambda_t|=1$.

Theorem \ref{thm:=1} immediately follows from the proposition below.
\begin{proposition}\label{prop:=1}
    The sequences that arise from the substitution rule
    \begin{equation}\label{eq:ex_subs_rule}
        \varrho(a)=abbabba \quad,\quad \varrho(b)=abbb.
    \end{equation}
are not in BMO.
\end{proposition}
We begin with some straightforward computations.
\[
M_{\varrho}= \begin{pmatrix}
    3 & 1 \\
    4 & 3
\end{pmatrix}
\]
we have that the eigenvalues are $\lambda_1 =5$ and $\lambda_2 =1$
\[
v_1 = \begin{pmatrix}
    \frac{1}{3} \\
    \frac{2}{3}
\end{pmatrix} \:,\: v_2 =\begin{pmatrix}
    1 \\ 
    -2
\end{pmatrix} \:,
u_1 =\begin{pmatrix}
    \frac{2}{3} &
    \frac{4}{3}
\end{pmatrix}.
\]

We have that
\[
e_1 =\frac{3}{2}v_1 +\frac{1}{2}v_2
\]
\[
e_2 = \frac{3}{4}v_1 -\frac{1}{4}v_2,
\]
hence, by \eqref{eq:disc_rho^k} we have
\begin{equation}\label{eq:exdisc}
\disc(\varrho^k(a))=\frac{1}{2}\:,\: \disc(\varrho^k(b))=-\frac{1}{4}.
\end{equation}
By \eqref{eq:NumofTiles}, we have
\begin{equation}\label{exnum}
    \begin{aligned}
        \#^k(a) &= \langle M_\varrho^ke_1,\mathds{1}\rangle= \inner{\frac{3}{2}\cdot 5^kv_1 +\frac{1}{2}v_2}{\mathds{1}}=\frac{3}{2}\cdot 5^k -\frac{1}{2},\\
\#^k(b)&= \langle M_\varrho^ke_2,\mathds{1}\rangle =\inner{\frac{3}{4}\cdot 5^kv_1 -\frac{1}{4}v_2}{\mathds{1}}= \frac{3}{4}5^k+\frac{1}{4}.
    \end{aligned}
\end{equation}
To compute $\Mean_k(a)$ and $\Mean_{k}(b)$, we use a recurrence formula to compute the sum of discrepancies appearing in \eqref{eq:sumofdiscs} and \eqref{eq:Mean}. Set
\[
a_k = \#^k(a) \cdot  \Mean_k(a) \quad , \quad  b_k = \#^{k}(b)\cdot \Mean_k(b).
\]

    For the substitution rule \eqref{eq:ex_subs_rule}, we have

The mean discrepancies are computed in Appendix~\ref{app:mean-recurrence}, using the notation $a_k, b_k$ as in~\eqref{eq:recurrence}.
We assume from here onwards that for every $a\in \AA$ the numbers $\disc^k(a)$ are constants and independent of $k$, and that the additive group generated by $\{\disc^k(a) \mid a\in \AA\}$ is cyclic (as in our example here, see \eqref{eq:exdisc}). 

\begin{definition}\label{def:shift}
   Given a word $w\in \AA^*$, for every letter $\alpha$ in $w$ we denote by $w_{<\alpha}$ the prefix of $w$ up to the letter $\alpha$, not including $\alpha$. Let $g>0$ be the generator of the cyclic group $\{\disc^k(\alpha) \mid \alpha \in \AA\}$, we say that the letter $\alpha$ in $w$ \emph{is shifted by $m\in \Z$}, if 
   $\disc(w_{<\alpha}) = \sum_{b\in w_{<\alpha}}\disc(b) = mg$.
\end{definition}

The blocks $a_{k-1}$ and $b_{k-1}$ are shifted by a constant that depends on the discrepancies.
Write a finite word as $w=\alpha_1\cdots\alpha_N$, and let $c_n$
be the right endpoint of its $n$th tile, with $c_0=0$. If the
occurrence of $\alpha_n$ has shift $m_n$, then
$\disc(\alpha_1\cdots\alpha_{n-1})=m_ng$. Hence
\begin{equation}\label{eq:c_n vs shift}
    c_n-n=m_ng+\disc(\alpha_n), \qquad 1\le n\le N.
\end{equation}

To study the BMO condition in the delicate case of equality, $\absolute{\lambda_t}=1$, it is crucial to understand the behaviour of every prefix, and in particular, how much each letter in that prefix is shifted. 

\begin{definition}\label{def:trackingmatrix}
    For an $a\in\AA$ and a word $w\in \AA^*$ consider the generating function 
    \[
    f_{a,w}(z) = \sum_{m\in\Z} a_mz^m, 
    \]
    where $a_m\in \Z_{\ge 0}$ stands for the number of appearances of the letter $a$ in $w$ that were shifted by exactly $m$. Observe that $f_{a,w}(z)$ is a finite sum for every $a\in\AA$ and $w\in\AA^*$. 
    The \emph{tracking matrix} of a substitution rule $\varrho$ is $M(z)$, where 
    \[
    [M(z)]_{ij} = f_{a_j,\varrho(a_i)}(z).
    \]
\end{definition}

We note that  $f_{a,w}(1)=\sum_{m\in\Z}a_m$, which is exactly the number of appearances of $a$ in $w$. Thus, by the definition of the tracking matrix, $M(1)=M_\varrho^T$.   

For the substitution rule in \eqref{eq:ex_subs_rule}, in view of \eqref{eq:exdisc}, we have $g=\frac{1}{4}$. By the above definition, it follows that the tracking matrix is:
\[
M(z)=\begin{pmatrix}
    f_{a,\varrho(a)}(z) & f_{b,\varrho(a)}(z) \\ f_{a,\varrho(b)}(z) & f_{b,\varrho(b)}(z)
\end{pmatrix} = 
\begin{pmatrix}
    3 & 2z+2z^2 \\
    1 & 1+z+z^2    
\end{pmatrix}.
\]

\begin{lemma}
    Let $g$ be the generator of the cyclic group $\langle\disc(a_i)\mid i\in\{1,\ldots,n\}\rangle$. For every $k\in\N$ and $i,j\in \{1\ldots,n\}$, the number of $a_j$'s shifted by $m\cdot g$ in $\varrho^{k}(a_i)$ is the coefficient of $z^m$ in $[M^k(z)]_{ij}$. 
\end{lemma}

\begin{proof}
The proof is by induction on $k$. Denote by $C_m([M(z)]_{ij})$ the coefficient of $z^m$ in $[M(z)]_{ij}$. Then for every $i,j\in \{1\ldots,n\}$ we have 
\[
\begin{aligned}
C_m([M^{k+1}(z)]_{ij}) &= 
C_m\br{\sum_{l=1}^n[M(z)]_{il}[M^k(z)]_{lj}} \\
&= 
\sum_{l=1}^n\sum_{r=-\infty}^\infty C_{r}\br{[M(z)]_{il}} C_{m-r}\br{[M^k(z)]_{lj}},
\end{aligned}
\]
where the sum over $r$ is always finite. It is left to show that the expression on the right-hand side stands for the number of $a_j$'s in $\varrho^{k+1}(a_i)$, shifted exactly by $mg$.

By the induction hypothesis, for every $r\in \Z$, the number of $a_j$'s shifted by exactly $(m-r)g$ in $\varrho^k(a_l)$ is $C_{m-r}\br{[M^k(z)]_{lj}}$. By the definition of $M(z)$, for every $r\in \Z$, the number of $a_l$'s shifted by exactly $rg$ in $\varrho(a_i)$ is $C_{r}\br{[M(z)]_{il}}$. In the product above, for each $l$, we multiply the number of appearances of $a_l$ in $\varrho(a_i)$ that were shifted by $r$ by the number of appearances of $a_j$ in $\varrho^k(a_l)$ that were shifted exactly by $(m-r)$. Since $\varrho^{k+1}(a_i) = \varrho^k(\varrho(a_i))$, the proof is complete.
\end{proof}

Our next goal is to show that for many indices $n$, the expression $c_n - n$ is far from the mean. For that, we find a sufficient upper bound for $C_{m}([M^k(z)]_{ij})$, for every $m\in\Z$ and $k\in\Z_{\ge 0}$. This in turn yields an upper bound for 
\[
\absolute{\set{n \in \{1,\ldots,\absolute{\varrho^k(\alpha)}\}\mid c_n-n=mg}}.
\]

We need the following technical lemma.
\begin{lemma}\label{lemma:tech_lemma}
    There exists a constant $a >0$ such that for all $k\in \Z_{\geq 0}$:
    \[
    \sum_{j=0}^{k-1}\frac{5^{j}}{\sqrt{j+1}} \leq a \frac{5^{k-1}}{\sqrt{k+1}}
    \]
\end{lemma}
\begin{proof}
    We will show that the following limit exists  
    \[
    \lim_{k\to \infty} \frac{\sqrt{k+1}}{5^{k-1}}\cdot \sum_{j=0}^{k-1}\frac{5^j}{\sqrt{j+1}}.
    \]
    First note that 
    \begin{equation}\label{eq:tech_lem_lower_bound}
    \frac{5^{k}-1}{4\cdot \sqrt{k+1}}= 
    \frac{1}{\sqrt{k+1}}\sum_{j=0}^{k-1}5^j
    \le \sum_{j=0}^{k-1}\frac{5^j}{\sqrt{j+1}}.
    \end{equation}
    For the upper bound, note that for every $u\in (0,1)$ we have that
    \begin{equation}\label{eq:tech_lem_upper_bound}
    \begin{aligned}
        \sum_{j=0}^{k-1}\frac{5^j}{\sqrt{j+1}} &= \sum_{0\leq j <uk}\frac{5^j}{\sqrt{j+1}}+\sum_{uk\leq j
        \leq k-1}\frac{5^{j}}{\sqrt{j+1}}
        \\
        &\leq \sum_{0\leq j<uk}5^{j} + \sum_{uk \leq j\leq k-1}\frac{1}{\sqrt{uk}}\cdot 5^{j} \\
        &\leq \frac{5^{uk+1}}{4}+\frac{1}{4\sqrt{uk}}5^{k}.
    \end{aligned}
    \end{equation}
    Combining  \eqref{eq:tech_lem_lower_bound} and \eqref{eq:tech_lem_upper_bound}, and multiplying by $\frac{\sqrt{k+1}}{5^{k-1}}$, we obtain
    \[
    \frac{5}{4}-\frac{1}{4\cdot 5^{k-1}}\leq \frac{\sqrt{k+1}}{5^{k-1}} \sum_{j=0}^{k-1}\frac{5^{j}}{\sqrt{j+1}} \leq \frac{25\sqrt{k+1}}{4\cdot 5^{(1-u)k}}+\frac{5\cdot \sqrt{k+1}} {4\sqrt{uk}},
    \]
    hence for every $u\in(0,1)$ we have
    \[
    \frac{5}{4}\leq \liminf_{k\to \infty} \frac{\sqrt{k+1}}{5^{k-1}}\sum_{j=0}^{k-1}\frac{5^j}{\sqrt{j+1}}\leq \limsup_{k\to\infty} \frac{\sqrt{k+1}}{5^{k-1}}\sum_{j=0}^{k-1}\frac{5^j}{\sqrt{j+1}} \leq \frac{5}{4\sqrt{u}}.
    \]
    Taking $u\to 1^{-}$, we get that 
    \[
    \lim_{k\to\infty}\frac{\sqrt{k+1}}{5^{k-1}}\sum_{j=0}^{k-1}\frac{5^j}{\sqrt{j+1}} = \frac{5}{4},
    \]
    and the assertion follows. 
\end{proof}

\begin{proposition}\label{prop:tracking-bound}
    There exists a constant $A > 0$ such that for all  $k\in \Z_{>0}$, $m \in \Z$ and $1\leq i,j\leq 2$ we have
    \[
    C_m([M^k(z)]_{ij}) \leq A\cdot \frac{5^k}{\sqrt{k+1}}.
    \]
\end{proposition}

\begin{proof}
    Recall that
    \[
    M(z)=\begin{pmatrix}
    3 & 2z+2z^2 \\
    1 & 1+z+z^2    
\end{pmatrix}.
    \]
    The eigenvalues of $M(z)$ are
    \[
    \lambda_1 = 3+z+z^2 \:,\: \lambda_2=1.
    \]
    The eigenvectors are
    \[
    v_1 = \begin{pmatrix}
        2 \\
        1
    \end{pmatrix} \:,\: v_2 = \begin{pmatrix}
        z+z^2 \\
        -1
    \end{pmatrix}.
    \]
    Denote $P(z)=3+z+z^2$, hence 
    \[
    M^k(z) = \frac{1}{2 + z + z^2} \begin{pmatrix} 2 & z + z^2 \\ 1 & -1 \end{pmatrix} \cdot \begin{pmatrix} P^k(z) & 0 \\ 0 & 1 \end{pmatrix} \cdot \begin{pmatrix} 1 & z + z^2 \\ 1 & -2 \end{pmatrix},
    \]
    hence
    \[
        M^k(z) = \frac{1}{P(z) - 1} \begin{pmatrix} 2P^k(z) + z + z^2 & 2(z + z^2)(P^k(z) - 1) \\ P^k(z) - 1 & P^k(z)(z + z^2) + 2 \end{pmatrix}.
    \]
    Denoting by $S_k(z) = \frac{P^k(z)-1}{P(z)-1}$ and computing the entries of $M^k(z)$ one by one we obtain:
    
   \begin{align*}
        &\frac{2P^k(z) + z + z^2}{P(z) - 1} = \frac{2P^k(z) - 2 + 2 + z + z^2}{P(z) - 1} = \frac{2(P^k(z) - 1)}{P(z) - 1} + 1 = 2S_k(z) + 1,
        \\
    &\frac{2(z + z^2)(P^k(z) - 1)}{P(z) - 1} = 2(z + z^2)S_k(z),
    \\
    &\frac{P^k(z) - 1}{P(z) - 1} = S_k(z), \\
    &\frac{P^k(z)(z + z^2) + 2}{P(z) - 1} = \frac{(z + z^2)(P^k(z) - 1) + 2 + z + z^2}{P(z) - 1} = (z + z^2)S_k(z) + 1,
   \end{align*}
    and thus
    \[
    M^k(z)  = I+S_k(z)\begin{pmatrix}
        2 & 2(z+z^2) \\
        1 & z+z^2
    \end{pmatrix}.
    \]

    It is left to bound the coefficients of  $S_k(z) = \sum_{\ell=0}^{k-1}P^\ell(z)$. We first prove that there exists a constant $b>0$ such that for every $\ell$, every coefficient of $P^\ell(z)$ is bounded by 
    \[
    b\cdot \frac{5^\ell}{\sqrt{\ell+1}}.
    \]
    Note that
    \[
    P^\ell(z)= (3+z+z^2)^\ell = \sum_{i=0}^{\ell}\binom{\ell}{i}\cdot 3^{\ell-i}\cdot (z+z^2)^i
    \]
    and
    \[
    (z+z^2)^i =z^{i}(1+z)^i = z^i\br{\sum_{j=0}^{i}\binom{i}{j}z^{j}} = \sum_{j=0}^{i}\binom{i}{j}z^{i+j},
    \]
    thus,
    \begin{equation}\label{eq:m_coefficient}
    P^\ell(z)= \sum_{i=0}^{\ell}\sum_{j=0}^{i}\binom{\ell}{i}\cdot \binom{i}{j}\cdot 3^{\ell-i}\cdot z^{i+j}.
    \end{equation}
    For the $z^m$ coefficient, substituting $i+j=m$, we obtain
    \[
    \binom{\ell}{i}\cdot \binom{i}{j}\cdot 3^{\ell-i}= \binom{\ell}{i}\cdot \binom{i}{m-i}\cdot 3^{\ell-i}.
    \]
    For every fixed $m$, since $j\le i$, we may obtain a contribution to the coefficient of $z^m$ in \eqref{eq:m_coefficient} wherever $\lceil m/2 \rceil \le i\le \min(\ell,m)$. Hence, the $z^m$ coefficient in \eqref{eq:m_coefficient} is 
    \[
    \sum_{i=\lceil m/2\rceil}^{\min (\ell,m)}\binom{\ell}{i} \cdot \binom{i}{m-i}\cdot 3^{\ell-i}.
    \]
    Since $\binom{i}{m-i}\leq \binom{i}{\lceil i/2\rceil}$ we have
    \[
    \sum_{i=\lceil m/2\rceil}^{\min (\ell,m)}\binom{\ell}{i} \cdot \binom{i}{m-i}\cdot 3^{\ell-i}\leq \sum_{i=\lceil m/2 \rceil}^{\min(\ell,m)}\binom{\ell}{i}\cdot \binom{i}{\lceil i/2 \rceil}\cdot 3^{\ell-i}\leq \sum_{i=0}^{\ell}\binom{\ell}{i}\cdot \binom{i}{\lceil i/2 \rceil}\cdot 3^{\ell-i}.
    \]
    By Stirling's approximation, for $a_n = \frac{\sqrt{n}}{4^n}\binom{2n}{n} \xrightarrow{n\to \infty}\frac{1}{\sqrt{\pi}}$. Since $(a_n)$ is monotonically increasing, substituting $n= \lceil i/2\rceil$ yields 
    \[
    \binom{i}{\lceil i/2\rceil} \leq\binom{2 \lceil i/2 \rceil}{\lceil  i/ 2 \rceil} < \frac{ 2^{i+1}}{\sqrt{\pi \lceil i/2 \rceil}} \leq \frac{2 \sqrt{2}\cdot 2^{i}}{\sqrt{\pi i}},
    \]
    for all $i\in \Z_{>0}$. Therefore 
    \begin{equation}\label{eq:coefficient_bound}
        \begin{aligned}
            \sum_{i=0}^{\ell}\binom{\ell}{i}\cdot \binom{i}{\lceil i/2 \rceil}\cdot 3^{\ell-i}&\leq 3^\ell+\sum_{i=1}^{\ell}\binom{\ell}{i}\cdot \binom{i}{\lceil i/2\rceil}\cdot 3^{\ell-i} \\ &\leq 3^\ell +\sum_{i=1}^{\ell}\binom{\ell}{i} \frac{2\sqrt{2} \cdot 2^{i}}{\sqrt{\pi i}}3^{\ell-i}.
        \end{aligned}
    \end{equation}
    We will bound the second expression in \eqref{eq:coefficient_bound}:
    \[
    \sum_{i=1}^{\ell}\binom{\ell}{i}\frac{2\sqrt{2}\cdot 2^{i}}{\sqrt{\pi i}}\cdot 3^{\ell-i} = 2\sqrt{\frac{2}{\pi}}\sum_{i=1}^{\ell}\sqrt{\binom{\ell}{i}\cdot 3^{\ell-i}\cdot 2^i}\cdot \left(\sqrt{\binom{\ell}{i}\cdot 3^{\ell-i}\cdot 2^i}\cdot \frac{1}{\sqrt{i}}\right).
    \]
    By the Cauchy-Schwarz inequality, we have
    \begin{equation}\label{eq:coefficient_bound2}
        \begin{aligned}
        \frac{8}{\pi}\left(\sum_{i=1}^{\ell}\sqrt{\binom{\ell}{i}\cdot 3^{\ell-i}\cdot 2^i}\cdot \left(\sqrt{\binom{\ell}{i}\cdot 3^{\ell-i}\cdot 2^i}\cdot \frac{1}{\sqrt{i}}\right)\right)^2\leq
        \\ 
        \frac{8}{\pi} \left(\sum_{i=1}^{\ell}\binom{\ell}{i}\cdot 3^{\ell-i}\cdot 2^i\right) \cdot \left( \sum_{i=1}^{\ell}\frac{\binom{\ell}{i}\cdot 3^{\ell-i}\cdot 2^i}{i} \right).
        \end{aligned}
    \end{equation}
    the first expression in \eqref{eq:coefficient_bound2} is bounded by $5^\ell$, for the second expression in \eqref{eq:coefficient_bound2}, using that $\frac{1}{i}\leq \frac{2}{i+1}$ for all $i\in \Z_{> 0}$, we obtain
\begin{equation}\label{eq:coefficient_bound3}
        \begin{aligned}
            \sum_{i=1}^{\ell}\frac{\binom{\ell}{i}\cdot 3^{\ell-i}\cdot 2^i}{i} &\leq \sum_{i=1}^{\ell}\frac{2}{i+1}\cdot \binom{\ell}{i}\cdot 3^{\ell-i}\cdot 2^i  \\
            & = \frac{2}{3(\ell+1)}\sum_{i=1}^{\ell}\binom{\ell+1}{i+1}\cdot 3^{(\ell+1)-i}\cdot 2^i \\ & \leq \frac{2}{\ell+1}\cdot 5^{\ell+1}.
    \end{aligned}
\end{equation}
    Combining \eqref{eq:coefficient_bound2} and \eqref{eq:coefficient_bound3}, yields
    \[
     \frac{8}{\pi}\left(\sum_{i=1}^{\ell}\sqrt{\binom{\ell}{i}\cdot 3^{\ell-i}\cdot 2^i}\cdot \left(\sqrt{\binom{\ell}{i}\cdot 3^{\ell-i}\cdot 2^i}\cdot \frac{1}{\sqrt{i}}\right)\right)^2 \leq \frac{16}{\pi}\cdot 5^\ell\cdot \frac{5^{\ell+1}}{\ell+1}.
    \]
    By \eqref{eq:coefficient_bound}, for all $m,\ell \in \Z_{>0}$, we have
    \[
    C_m(P^\ell(z)) \leq 3^\ell + \sqrt{\frac{80}{\pi (\ell+1)}}\cdot 5^\ell \leq \br{1+\sqrt{\frac{80}{\pi}}}\cdot \frac{5^{\ell}}{\sqrt{\ell+1}}.
    \]
    Denote $a=1+\sqrt{\frac{80}{\pi}}$ and recall that our tracking matrix is
    \[
    M^k(z)  = I+S_k(z)\begin{pmatrix}
        2 & 2(z+z^2) \\
        1 & z+z^2
    \end{pmatrix}.
    \]
    Hence, for every $m$ we have
    \[
    C_m(S_{k}(z))=C_{m}\left(\sum_{\ell=0}^{k-1}P^\ell(z)\right) =\sum_{\ell=0}^{k-1}C_{m}(P^\ell(z))\leq a\cdot \sum_{\ell=0}^{k-1}\frac{5^\ell}{\sqrt{\ell+1}}.
    \]
    By Lemma \ref{lemma:tech_lemma}, the proof is complete.

\end{proof}

\begin{proof}[Proof of Proposition \ref{prop:=1}]
    Let $\varrho$ be the substitution rule in \eqref{eq:ex_subs_rule}, let $2\le k\in \Z$ and denote by $c_n$ the sequence that is obtained from $\varrho^k(a)$. Recall that $g=\frac14$ and denote by 
    \[
    J_{k}(a) = \left[ \text{Mean}_{k}(a)-\log k,\text{Mean}_k(a)+\log k \right],
    \]
    so by Proposition~\ref{prop:tracking-bound} we have that
    \[
    \absolute{\set{n\in\set{1,\ldots,\absolute{\varrho^k(a)}} \mid  c_n-n \in J_{k}(a)}}\leq 8A\cdot \frac{5^k\cdot \log k}{\sqrt{k+1}}.
    \]
    Since there exists $C>0$ such that $|\varrho^{k}(a)| \geq C\cdot 5^k$, we have at least $C\cdot \left(1-8A\cdot \frac{\log k}{\sqrt{k+1}}\right)\cdot 5^k$ elements such that the distance from the mean is at least $\log k$. Thus
\begin{equation*}
    \begin{aligned}  
    &\frac{1}{|\varrho^k(a)|}\sum_{n=1}^{|\varrho^k(a)|}\absolute{c_n-n-\text{Mean}_k(a)} \geq \\ 
    &\frac{C\cdot \left(1-8A\cdot \frac{\log k}{\sqrt{k+1}}\right)\cdot 5^k\cdot \log k} {|\varrho^k(a)|} \xrightarrow{k\to\infty}\infty
\end{aligned}
\end{equation*}
which implies that every sequence that arises from $\varrho$ is not BMO.

\end{proof}

\input{Appendix}

\bibliographystyle{siam}
\bibliography{BMO_Condition_for_Substitution_Sequences}


\end{document}

%% file: Appendix.tex
\appendix
\section{A recurrence for the mean discrepancies}\label{app:mean-recurrence}

In the proof of Theorem~\ref{thm:=1}, the uniform coefficient bound
in Proposition~\ref{prop:tracking-bound} allows us to count endpoint
discrepancies in an interval centered at $\Mean_k(a)$ without computing
the mean itself. Here we illustrate how such means can be computed
recursively, using the substitution from Section~\ref{sec:proof_example}
to derive a recurrence for the sums of right-endpoint discrepancies.
Set
\[
 a_k=\#^k(a)\Mean_k(a),\qquad b_k=\#^k(b)\Mean_k(b).
\]
By \eqref{eq:exdisc}, a single tile of type $a$ contributes $1/2$
at its right endpoint, and a single tile of type $b$ contributes $-1/4$.
Thus $a_0=1/2$ and $b_0=-1/4$.

\begin{lemma}\label{lemma:reccurenceformula}
For every $k\geq 1$,
\begin{equation}\label{eq:recurrence}
\begin{aligned}
 a_k &= 3a_{k-1}+4b_{k-1}
       +\frac32\left(\frac34 5^{k-1}+\frac14\right),\\
 b_k &= a_{k-1}+3b_{k-1}+\frac9{16}5^{k-1}+\frac3{16}.
\end{aligned}
\end{equation}
\end{lemma}

\begin{proof}
We view $\varrho^k(b)$ as
$\varrho^{k-1}(a)\varrho^{k-1}(b)\varrho^{k-1}(b)\varrho^{k-1}(b)$.
For the first block the sum of the right-endpoint discrepancies is
$a_{k-1}$. In the second block, the discrepancy at each right endpoint
is the discrepancy measured from the start of that block plus
$\disc(\varrho^{k-1}(a))=1/2$. Summing over its right endpoints therefore
gives $b_{k-1}+\tfrac12\#^{k-1}(b)$. For the third and fourth blocks,
the preceding discrepancies are $1/2-1/4=1/4$ and $1/2-1/4-1/4=0$,
respectively. Thus
\[
 b_k=a_{k-1}+3b_{k-1}+\tfrac34\#^{k-1}(b).
\]
In $\varrho^k(a)=\varrho^{k-1}(abbabba)$, the three $a$-blocks
all start at discrepancy zero, and the four $b$-blocks start at
discrepancies $1/2,1/4,1/2,1/4$, in that order. Hence
\[
 a_k=3a_{k-1}+4b_{k-1}+\tfrac32\#^{k-1}(b).
\]
Substituting the value of $\#^{k-1}(b)$ from \eqref{exnum} gives
\eqref{eq:recurrence}.
\end{proof}

The computation in Lemma \ref{lemma:reccurenceformula} can be done similarly for any substitution rule to obtain a recurrence formula as the one in \eqref{eq:recurrence}, which in turn can be solved using standard methods for solving vector recurrence formulas (see e.g. \cite[\S 3.2]{Elaydi}). Nonetheless, in the case of this example, subtracting twice the second equation of \eqref{eq:recurrence}
from the first gives 
\[
a_k-2b_k=a_{k-1}-2b_{k-1}=1.
\]
Thus, substituting it back into \eqref{eq:recurrence} yields 
\[
 b_k=5b_{k-1}+\frac9{16}5^{k-1}+\frac{19}{16},
\]
and using standard methods, we obtain
\[
\begin{aligned}
 a_k&=\frac9{40}k5^k+\frac3{32}5^k+\frac{13}{32},\\
 b_k&=\frac9{80}k5^k+\frac3{64}5^k-\frac{19}{64}.
\end{aligned}
\]
Dividing by the respective tile counts in \eqref{exnum} yields
\[
 \Mean_k(a)=\frac{3}{20}k+O(1),\qquad
 \Mean_k(b)=\frac{3}{20}k+O(1).
\]
In particular, both means grow linearly, whereas
Proposition~\ref{sufficientconditionfornotBMO} requires a mean
that is not $O(k)$.